\documentclass{amsart}%
\usepackage{amsmath,amssymb,latexsym,mathrsfs}
\usepackage[mathscr]{eucal}
\usepackage{enumerate}
\usepackage{color}%
\usepackage{amsmath}%
\usepackage{amsfonts}%
\usepackage{amssymb}%
\usepackage{graphicx}
\providecommand{\U}[1]{\protect\rule{.1in}{.1in}}

\theoremstyle{remark}

\begin{document}
\title{Finite-Dimensional Posets}
\author{Efe A. Ok}
\address{Department of Economics and Courant Institute of Mathematical Sciences, New
York University}
\email{efe.ok@nyu.edu}
\subjclass[2020]{Primary 06A07, 06A06, 54B20; Secondary 06F20}
\date{November 16, 2026}
\keywords{Dushnik-Miller dimension, posets of final segments, interval orders,
semiorders, layered incidence orders, po-groups}

\begin{abstract}
We study the problem of determining when a poset $X=(X,\succcurlyeq)$ has
finite (Dushnik-Miller) dimension. Our main result shows that $(X,\succcurlyeq
)$ is finite-dimensional whenever its incomparable height is finite and the
set of all principal final segments in $X$, ordered by inclusion, has finite
width. We illustrate the scope of this result through several applications.

\end{abstract}
\maketitle

\section{Introduction}

The (Dushnik-Miller) \textit{dimension} of a partially ordered set
$(X,\succcurlyeq)$ (or of the partial order $\succcurlyeq$) is the least
cardinality of a family of linear extensions of $\succcurlyeq$ whose
intersection is $\succcurlyeq$. This is a combinatorial invariant that is
studied extensively in the case of finite posets, and it connects to various
fields such as graph theory and discrete geometry. However, determining
whether an infinite poset has finite dimension is often a difficult problem.
Much of the literature on the dimension of posets is concerned with obtaining
sharp upper bounds for the dimension of certain classes of posets, or
examining the rate of growth of the dimension as the size of the posets
increases. By contrast, the purpose of this paper is to develop some
sufficient conditions to ensure the finite-dimensionality of a given poset,
without worrying at the outset about how high that dimension may be.

There are some classical results that provide a starting point. First, every
poset of finite width has finite dimension (Dilworth \cite{DIL}). Second,
every semiorder has dimension at most 3 (Rabinovitch \cite{Rab1}). More
generally, under certain restrictions on their heights, interval orders are
finite-dimensional (Rabinovitch \cite{Rab2}). Our objective is to identify
structural conditions that extend beyond these familiar classes.

The central idea of this paper is to associate with every poset
$(X,\succcurlyeq)$ an auxiliary poset whose ground set is the set of all
principal final segments of the original poset (i.e., the set of all sets of
the form $\{y\in X:y\succ x\}$ where $x$ varies over $X$), and whose order is
the containment relation. We denote this latter poset by $\sigma
(X,\succcurlyeq).$ The order structure of $\sigma(X,\succcurlyeq)$ may be
considerably simpler than that of $(X,\succcurlyeq)$. Indeed, $\succcurlyeq
$-comparable points in $X$ generate comparable final segments (in the reverse
direction), while the final segments generated by $\succcurlyeq$-incomparable
elements may even be identical. The width of $\sigma(X,\succcurlyeq)$ cannot
exceed the width of $(X,\succcurlyeq),$ and the discrepancy may be
substantial. For instance, if $\succcurlyeq$ is an interval order (even with
infinite width), $\sigma(X,\succcurlyeq)$ is a chain.

Our main result says that if the width of $\sigma(X,\succcurlyeq)$ is finite,
and the lengths of the chains in $(X,\succcurlyeq)$ that are entirely
incomparable to some elements of $X$ are uniformly bounded, then the dimension
of $(X,\succcurlyeq)$ must be finite. (We call the sup of these lengths the
\textit{incomparable height} of $(X,\succcurlyeq)$.) Neither condition alone
is sufficient for this, but together they yield a finite bound on dimension,
even when $(X,\succcurlyeq)$ is of infinite width and height. In addition, a
finite-width removal argument yields a useful corollary that recovers familiar
sufficient conditions for interval orders and their finite-width enlargements.
We consider the dual formulation of our main result as well, for that version
lets us establish the finite-dimensionality of certain posets not covered by
the original theorem. Finally, we also show that the finiteness of the
incomparable height requirement in our main theorem can be relaxed to the
existence of a finite partition of $X$ such that restricting $\succcurlyeq$ to
each of the cells of the partition yields a subposet of $(X,\succcurlyeq)$
with finite incomparable height.

The proof of our main result is based on explicit dimension bounds for finite
posets. We first obtain such a bound for bipartite posets in terms of the
width of their associated principal final segment posets. We then extend this
estimate to posets of bounded height by partitioning their elements according
to rank. The incomparable height condition then allows us to reduce the
general finite case to subposets with (uniformly) bounded height. Finally, we
make a compactness argument to pass to arbitrary posets.

To illustrate the scope of our main theorem, we look at several examples. In
particular, we examine the class of layered incidence posets. The ground sets
of these posets are partitioned into countably many antichains, with arbitrary
prescribed incidence relations between consecutive layers and total
comparability between layers separated by at least two steps. We show that a
uniform bound on the widths of families of successive incidence neighborhoods,
ordered by inclusion, guarantees finite dimensionality of the underlying
poset. This construction accommodates many geometric incidence relations
arising from metric balls, as well as relations defined through containment of
sets. These posets may have infinite height and width, need not be interval
orders, and may have arbitrarily large, but finite, dimension. We also apply
our main theorem to obtain sufficient conditions for an abelian partially
ordered group to be finite-dimensional.

The paper is organized as follows. In Section 2.1 we review the relevant
terminology from the theory of posets, and formulate our problem in precise
terms. In Section 2.2 we prove that a poset has dimension at most $k$ iff
every finite subposet of it has dimension at most $k.$ This result is not new,
but it is not widely known. As it is essential for our work, we provide a
self-contained proof for it. In Section 3.1, we introduce the poset of
principal final segments of a given poset, and consider several examples to
illustrate the simplification one may achieve by going from $(X,\succcurlyeq)$
to $\sigma(X,\succcurlyeq)$. In Sections 3.2-3.4, we deduce our main result
and some of its corollaries. Section 3.5 proves the generalization we
mentioned above. Finally, Section 3.6 provides several applications that aim
to demonstrate the applicability of our main results. Among these are interval
orders, finite-dimensional preorders, containment orders for balls in Hilbert
spaces, layered incidence orders, and partially ordered groups. We conclude in
Section 4 with a brief discussion of open problems on finding intrinsic
structural characterizations of finite-dimensional posets.

\section{Preliminaries}

\subsection{Elements of Ordered Sets}

By a \textbf{partial order} $\succcurlyeq$ on a nonempty set $X$, we mean a
reflexive, antisymmetric, and transitive binary relation on $X.$ (We denote
the asymmetric part of $\succcurlyeq$ as $\succ$.) Two elements $x$ and $y$ of
$X$ are said to be $\succcurlyeq$\textbf{-comparable} if either $x\succcurlyeq
y$ or $y\succcurlyeq x$. If $x$ and $y$ are not $\succcurlyeq$%
{\normalsize -comparable, we write }$x\,\Vert\,y$. For any nonempty
$A\subseteq X,$ by the expression $x\succ A$ we mean $x\succ a$ for all $a\in
A.$ Similarly, $x\,\Vert\,A$ means $x\,\Vert\,a$ for all $a\in A.$ The
expressions $A\succ B$ and $A\,\Vert\,B$ are similarly understood.

When any two elements of $X$ are $\succcurlyeq${\normalsize -comparable}, we
say that{\normalsize \ }$\succcurlyeq$ is a \textbf{linear order} on $X$. For
any nonempty subset $A$ of $X,$ the \textbf{restriction}{\normalsize \ of
}$\succcurlyeq$ to $A$ is the partial order on $A$ defined as $\succcurlyeq
\!|_{A}:=\,\succcurlyeq\,\cap\,(A\times A).$ A (linear) partial order
$\trianglerighteq$ on $X$ is said to be a (\textbf{linear}{\normalsize )}
\textbf{extension} of $\succcurlyeq$ if $\succ\,\subseteq\,\vartriangleright$,
where $\vartriangleright$ is the asymmetric part of $\trianglerighteq$.

A \textbf{poset} {\normalsize (resp., \textbf{loset}) }is an ordered pair
$(X,\succcurlyeq)$ where $X$ is a nonempty set and $\succcurlyeq$ is a partial
(resp., linear) order on $X.$ One often refers to $X$ as the \textit{ground
set }of $(X,\succcurlyeq)$; a \textbf{finite poset }is one with a finite
ground set. The \textbf{dual} of $(X,\succcurlyeq)$ is the poset
$(X,\preccurlyeq)$ where $x\preccurlyeq y$ iff $y\succcurlyeq x.$ For any
nonempty $A\subseteq X,$ the poset $(A,\succcurlyeq\!|_{A})$ is called a
\textbf{subposet}{\normalsize \ of }$(X,\succcurlyeq)$. If $(A,\succcurlyeq
\!|_{A})$ is order-isomorphic to a poset $(B,\succcurlyeq_{B}),$ that is,
{\normalsize there is} a bijection $f:A\rightarrow B$ such that $a\succcurlyeq
a^{\prime}$ iff $f(a)\succcurlyeq_{B}f(a^{\prime}),$ for every $a,a^{\prime
}\in A,$ we say that $(X,\succcurlyeq)$ contains a copy of $(B,\succcurlyeq
_{B}).$

By $\mathbf{2+2}{\normalsize ,}$ we mean the poset $(B,\succcurlyeq_{B})$
where $B:=\{b_{1},...,b_{4}\}$, and $b_{1}\succ_{B}b_{2}$ and $b_{3}\succ
_{B}b_{4}$ (with no other strict comparisons). By $\mathbf{3+1}{\normalsize ,}%
$ we mean the poset $(B,\succcurlyeq_{B})$ where $B:=\{b_{1},...,b_{4}\}$, and
$b_{1}\succ_{B}b_{2}\succ_{B}b_{3}$ (with no other strict comparisons). If a
poset $(X,\succcurlyeq)$ does not contain a copy of $\mathbf{2+2}%
{\normalsize ,}$ we say that $\succcurlyeq$ is an \textbf{interval
order}{\normalsize \ on }$X.$ If $(X,\succcurlyeq)$ does not contain a copy of
either $\mathbf{2+2}{\normalsize \ }$or $\mathbf{3+1}{\normalsize ,}$ we say
that $\succcurlyeq$ is a \textbf{semiorder }{\normalsize on }$X.$

A $\succcurlyeq$\textbf{-chain }{\normalsize in }$X$ is a nonempty subset of
$X$ any two elements of which are $\succcurlyeq${\normalsize -comparable.
Dually, an }$\succcurlyeq$\textbf{-antichain }{\normalsize in }$X$ is a subset
of $X$ no two distinct elements of which are $\succcurlyeq$%
{\normalsize -comparable. (A singleton subset of }$X$ is both a $\succcurlyeq
${\normalsize -chain and an }$\succcurlyeq${\normalsize -antichain in }%
$X$.{\normalsize ) If the entire }$X$ is an $\succcurlyeq$%
{\normalsize -antichain}\textbf{\ }{\normalsize in }$X$, we refer to the poset
$(X,\succcurlyeq)$ as an \textbf{antichain}{\normalsize . (Dually, many
authors use the terms \textit{chain} and \textit{loset} interchangeably.) The
extended positive integers }$\sup\{\left\vert C\right\vert :C$ is a
$\succcurlyeq${\normalsize -chain}\textbf{\ }{\normalsize in }$X\}$ and
$\sup\{\left\vert C\right\vert :C$ is a $\succcurlyeq${\normalsize -antichain}%
\textbf{\ }{\normalsize in }$X\}$ are called the {\normalsize \textbf{height}
and \textbf{width }of }$(X,\succcurlyeq)$, and denoted as
height$(X,\succcurlyeq)$ and width$(X,\succcurlyeq),$ respectively.

For any poset $(X,\succcurlyeq),$ one can use the Axiom of Choice to prove
that there exists a (possibly infinite) collection $\mathcal{L}$ of linear
extensions of $\succcurlyeq$ with $\succcurlyeq$ $=\bigcap\mathcal{L}$. (Any
such $\mathcal{L}$ is said to \textbf{realize} $\succcurlyeq$.) We say that
$(X,\succcurlyeq)$ is \textbf{finite-dimensional} if there exists a finite
realizer of $\succcurlyeq$, and that $(X,\succcurlyeq)$ is
\textbf{infinite-dimensional} otherwise. In the former case, the
\textbf{dimension}{\normalsize \ }of $(X,\succcurlyeq),$ which we denote by
$\dim(X,\succcurlyeq)$, is defined as the smallest positive integer $d$ such
that there is a realizer $\mathcal{L}$ of $\succcurlyeq$ with $\left\vert
\mathcal{L}\right\vert =d.$ (In the latter case we set $\dim(X,\succcurlyeq
):=\infty$.) For instance, endowing them with their coordinatewise orders,
$\mathbb{R}^{n}$ becomes a finite-dimensional poset, whereas $\mathbb{R}%
^{\mathbb{N}}$ becomes an infinite-dimensional poset.

A classical result of poset theory is that $\dim(X,\succcurlyeq)\leq$
width$(X,\succcurlyeq)$ which is a consequence of Dilworth's decomposition
theorem.\footnote{The notion of dimension for posets was introduced in the
landmark paper Dushnik and Miller \cite{D-M}. For an excellent introduction to
the related theory, see Trotter \cite{TR}. The said inequality is proved as
Theorem 7.2 of that book.} Thus, every poset with finite width is
finite-dimensional. But the converse is far from true. For instance, the
dimension of any antichain with at least two elements is 2. Our main results
aim to identify new classes of finite-dimensional posets with infinite width.

\subsection{Compactness of Dimension}

The starting point of the present project is the observation that the notion
of \textit{order-dimension}{\normalsize \ }is compact in the sense that the
dimension of a poset $(X,\succcurlyeq)$ is at most $k$ iff the dimension of
every finite subposet of $(X,\succcurlyeq)$ is at most $k$. Put differently,%
\[
\dim(X,\succcurlyeq)=\sup\dim(A,\succcurlyeq\!|_{A})
\]
where the $\sup$ runs over all finite subposets $(A,\succcurlyeq\!|_{A})$ of
$(X,\succcurlyeq)$. This result is not well-known, but it is not
new.\footnote{All the way back in 2017, Rich Stanley posed this question to me
in a private communication. I did not know of the Harzheim reference at the
time. I produced the answer pedantically by using Tychonoff's theorem, but did
not see a reason to publish it at the time.} Insofar as we were able to trace,
it goes back to Harzheim \cite{Harz}, and it is mentioned in Kelly and Trotter
\cite{K-T}. As recently as 2026, it was rediscovered by Bergman \cite{Bergman}%
. Like Harzheim, Bergman deduces this result from the compactness theorem of
first-order logic (attributing the idea to Theodore Slaman). He says his
earlier proofs used either ultraproducts or a lengthy transfinite induction.
As it is fundamental for the present paper, and perhaps to demystify it a bit,
we offer below a direct proof of this result using Tychonoff's theorem. Our
approach is very similar to the modern (topological) proofs of the de
Bruijn-Erd\"{o}s theorem on the chromatic number of an infinite graph.

\bigskip

\noindent\textsc{Theorem 1.}\textit{\ }\textsl{Let }$(X,\succcurlyeq)$
\textsl{be a poset every finite subposet of which has dimension at most }%
$k$\textsl{. Then,} $\dim(X,\succcurlyeq)\leq k$.

\smallskip

\textit{Proof. }{\normalsize Define }$\Omega:=\{0,1\}^{X\times X}.$ We endow
$\{0,1\}$ with the discrete topology, and $\Omega$ with the product topology.
By Tychonoff's theorem, this makes $\Omega$ a compact Hausdorff space. Next,
we {\normalsize denote the set of all linear orders on }$X$ by $\mathcal{L}%
{\normalsize (X).}$ Identifying any $\geq$ in $\mathcal{L}{\normalsize (X)}$
with its indicator function $1_{\geq},$ we can think of $\mathcal{L}%
{\normalsize (X)}$ as the closed subset $\{1_{\geq}:$ $\geq$ $\in$
$\mathcal{L}{\normalsize (X)\}}$ of $\Omega$. In this manner, we think of
$\mathcal{L}{\normalsize (X)}$ as a compact Hausdorff space. In turn,
$\mathcal{L}{\normalsize (X)}^{k}$ is compact in the product topology.

For any $x,y\in X,$ we define%
\[
C_{x,y}:=\{(\geq_{1},...,\geq_{k})\in\mathcal{L}{\normalsize (X)}^{k}%
:x>_{i}y\text{ for all }i=1,...,k\}
\]
if $x\succ y$, and
\[
D_{x,y}:=\{(\geq_{1},...,\geq_{k})\in\mathcal{L}{\normalsize (X)}^{k}%
:x>_{i}y\text{ for some }i=1,...,k\}
\]
if $x$\thinspace$\Vert\,y$. Each $C_{x,y}$ is closed, being the intersection
of clopen cylinder sets. Each $D_{x,y}$ is closed as well, being the finite
union of such sets.

Let $\mathcal{C}$ be the collection of all sets of the form $C_{x,y}$ and
$D_{x,y}$ (as $(x,y)$ varies over $X^{2}$). We claim that $\mathcal{C}$ has
the finite intersection property. To see this, take any finite subset
$\mathcal{C}_{0}$ of $\mathcal{C}$. Obviously, only finitely many elements of
$X$ appear in the definitions of the members of $\mathcal{C}_{0}$. Let $F$ be
that set of elements of $X.$ By hypothesis, $\dim(F,\succcurlyeq\!|_{F})\leq
k,$ so there exist (not necessarily distinct) linear orders $\trianglerighteq
_{1,F},...,\trianglerighteq_{k,F}$ on $F$ such that $\succcurlyeq\!|_{F}=$
$\trianglerighteq_{1,F}\cap\cdot\cdot\cdot\cap\trianglerighteq_{k,F}$. Now,
for each $i,$ let $\trianglerighteq_{i,F}^{\prime}$ stand for the partial
order on $X$ such that $x$ $\vartriangleright_{i,F}^{\prime}$ $y$ iff $x$
$\vartriangleright_{i,F}$ $y $, and extend $\trianglerighteq_{i,F}^{\prime}$
to a linear order $\trianglerighteq_{i}$ on $X$ by the Szpilrajn theorem. As
$(\trianglerighteq_{1},...,\trianglerighteq_{k})\in\bigcap\mathcal{C}_{0}$,
our claim is proved.

As $\mathcal{L}{\normalsize (X)}^{k}$ is compact, and $\mathcal{C}$ has the
finite intersection property, $\bigcap\mathcal{C}\neq\varnothing$.$\ $Pick any
$(\geq_{1},...,\geq_{k})$ in this intersection. Then, $x\succ y$ implies
$x>_{i}y$ for all $i=1,...,k,$ while $x$\thinspace$\Vert\,y$ implies
$x$\thinspace$>_{i}\,y>_{j}x$ for some $i,j=1,...,k.$ It follows that
$\succcurlyeq$ $=$ $\geq_{1}\cap\cdot\cdot\cdot\cap\geq_{k}$, and we are done.
$\blacksquare$

\bigskip

The following application shows how useful Theorem 1 is.

\bigskip

\noindent\textsc{Corollary 2.}\textit{\ }\textsl{For any poset }%
$(X,\succcurlyeq)$ \textsl{and nonempty proper subset }$A$\textsl{\ of }%
$X$\textsl{,}%
\[
\dim(X,\succcurlyeq)\leq\dim(X\backslash A,\succcurlyeq\!|_{X\backslash
A})+2\text{width}(A,\succcurlyeq\!|_{A}).
\]

\textit{Proof. }If the right-hand side is $\infty,$ there is nothing to prove,
so we assume otherwise. Put $k:=$ width$(A,\succcurlyeq\!|_{A}),$ and take any
$b\in X\backslash A.$ Let $F$ be any nonempty finite subset of
$X{\normalsize ,}$ and put $G:=F\cup\{b\}.$ Suppose $G\cap A\neq\varnothing$.
Then, by Dilworth's decomposition theorem, $G\cap A$ can be partitioned into
at most $k$ many $\succcurlyeq$-chains, say, $C_{1},...,C_{l}$, in $X$. In
turn, applying Hiraguchi's chain removal theorem\footnote{This theorem was
proved originally by Hiraguchi \cite{HIR}. It is given as Theorem 9.1 in
\cite{TR}.} successively,%
\begin{align*}
\dim(G,\succcurlyeq\!|_{G})  & \leq\dim(G\backslash C_{1},\succcurlyeq
\!|_{G\backslash C_{1}}))+2\\
& \leq\dim(G\backslash(C_{1}\cup C_{2}),\succcurlyeq\!|_{G\backslash(C_{1}\cup
C_{2})}))+4\\
& \leq\cdot\cdot\cdot\\
& \leq\dim(G\backslash A,\succcurlyeq\!|_{G\backslash A}))+2l
\end{align*}
(As $b\in G$ but $b\notin C_{i}$ for any $i,$ we have $G\backslash(C_{1}%
\cup\cdot\cdot\cdot\cup C_{l})\neq\varnothing$.) Of course, the final
inequality holds trivially when $G\cap A=\varnothing$. Since $F\subseteq
G\subseteq X$ and $l\leq k,$ we conclude that%
\[
\dim(F,\succcurlyeq\!|_{F})\leq\dim(X\backslash A,\succcurlyeq\!|_{X\backslash
A}))+2k.
\]
In view of the arbitrary choice of $F,$ and Theorem 1, we are done.
$\blacksquare$

\section{The Main Result}

\subsection{Posets of Final Segments}

Let $(X,\succcurlyeq)$ be a poset. For any $x\in X,$ we define $x^{\Uparrow
}:=\{z\in X:z\succ x\}$; any such set is referred to as a \textbf{principal
final segment} of $(X,\succcurlyeq).$ (In what follows, when the partial order
that is used may not be clear from the context, we write $x^{\Uparrow
,\succcurlyeq}$ for $x^{\Uparrow}$.) We define $X^{\Uparrow}:=\{x^{\Uparrow
}:x\in X\},$ and order this set by the containment ordering. We call the
resulting poset the \textbf{poset of} \textbf{principal final segments in}
$(X,\succcurlyeq)$ and denote it by $\sigma(X,\succcurlyeq).$ Thus:%
\[
\sigma(X,\succcurlyeq):=(X^{\Uparrow},\supseteq).
\]
This poset will play an essential role in the present work.

As distinct elements of a poset may induce identical final segments, the
structure of the poset of principal final segments in $(X,\succcurlyeq)$ is at
times considerably simpler than that of $(X,\succcurlyeq)$. Moreover,
$\succcurlyeq$-comparable points generate $\supseteq$-comparable principal
final segments. Consequently, we always have width$(\sigma(X,\succcurlyeq
))\leq$ width$(X,\succcurlyeq)$; in fact, a poset with infinite width may
generate a poset of principal final segments that has width
1.\footnote{Admittedly, the situation is reversed in the case of height. We
always have height$(X,\succcurlyeq)\leq$ height$(\sigma(X,\succcurlyeq))$, and
a poset with height 2 (= a bipartite poset) may have a final segment poset
with infinite height. For example, consider the poset $(\mathbb{N}%
{\normalsize ,}\succcurlyeq)$ where $a\succ b$ iff $b$ is odd and $a$ is an
even number with $a\leq b+1.$ Then, height$(\mathbb{N}{\normalsize ,}%
\succcurlyeq)=2$ whereas height$(\sigma(\mathbb{N}{\normalsize ,}%
\succcurlyeq))=\infty$. But, $\sigma(\mathbb{N}{\normalsize ,}\succcurlyeq)$
is still a much simpler poset than $(\mathbb{N}{\normalsize ,}\succcurlyeq);$
it is a loset that is order-isomorphic to $(\mathbb{N}{\normalsize ,\geq)}$.}
The following examples are meant to illustrate this.

\bigskip

\noindent\textsc{Example 1.}\textsf{\textbf{\ }}Figure 1 depicts the Hasse
diagrams of five examples of posets along with their final segment posets.

\ifx0.7\undefined

\fi

\unitlength0.8 mm \begin{picture}(38,65)(0,0)
\put(70,62){\makebox(0,0)[cc]{{\bf {\footnotesize Figure 1}}}}
\put(30,55){\makebox(0,0)[cc]{{\bf {\small $(X\succcurlyeq)$}}}}
\put(110,55){\makebox(0,0)[cc]{{\bf {\small $\sigma(X\succcurlyeq)$}}}}
\linethickness{0.2mm}
\multiput(10,45)(0.12,-0.15){98}{\line(0,-1){0.15}}
\multiput(22,45)(0.12,-0.15){98}{\line(0,-1){0.15}}
\multiput(34,45)(0.12,-0.15){98}{\line(0,-1){0.15}}
\multiput(10,30)(0.12,0.05){300}{\line(0,-1){0.15}}
\linethickness{0.25mm}
\put(10,30){\line(0,1){15}}
\put(22,30){\line(0,1){15}}
\put(34,30){\line(0,1){15}}
\put(46,30){\line(0,1){15}}
\linethickness{0.2mm}
\put(10,45){\circle*{2}}
\put(22,30){\circle*{2}}
\put(22,45){\circle*{2}}
\put(10,30){\circle*{2}}
\put(34,30){\circle*{2}}
\put(34,45){\circle*{2}}
\put(46,30){\circle*{2}}
\put(46,45){\circle*{2}}
\put(28,10){\circle*{2}}
\put(19,10){\circle*{2}}
\put(10,10){\circle*{2}}
\put(37,10){\circle*{2}}
\put(46,10){\circle*{2}}
\put(28,0){\circle*{2}}
\put(108,20){\circle*{2}}
\put(108,10){\circle*{2}}
\put(108,0){\circle*{2}}
\linethickness{0.2mm}
\put(90,45){\circle*{2}}
\put(102,45){\circle*{2}}
\put(108,30){\circle*{2}}
\put(114,45){\circle*{2}}
\put(126,45){\circle*{2}}
\linethickness{0.2mm}
\multiput(102,45)(0.12,-0.3){50}{\line(0,-1){0.15}}
\multiput(90,45)(0.12,-0.10){145}{\line(0,-1){0.15}}
\multiput(108,30)(0.12,0.3){50}{\line(0,-1){0.15}}
\multiput(108,30)(0.12,0.10){145}{\line(0,-1){0.15}}
\put(28,20){\circle*{2}}
\linethickness{0.2mm}
\multiput(28,20)(0.12,-0.135){75}{\line(0,-1){0.15}}
\multiput(28,0)(0.12,0.135){75}{\line(0,-1){0.15}}
\multiput(19,10)(0.12,0.135){75}{\line(0,-1){0.15}}
\multiput(19,10)(0.12,-0.135){75}{\line(0,-1){0.15}}
\multiput(28,20)(0.12,-0.065){144}{\line(0,-1){0.15}}
\multiput(28,0)(0.12,0.0655){144}{\line(0,-1){0.15}}
\multiput(09,10)(0.12,0.065){162}{\line(0,-1){0.15}}
\multiput(09,10)(0.12,-0.065){162}{\line(0,-1){0.15}}
\linethickness{0.25mm}
\put(28,20){\line(0,-1){20}}
\linethickness{0.25mm}
\put(108,20){\line(0,-1){20}}
\put(28,-10){\circle*{2}}
\put(19,-20){\circle*{2}}
\put(10,-20){\circle*{2}}
\put(37,-20){\circle*{2}}
\put(46,-20){\circle*{2}}
\put(52,-20){\circle*{2}}
\put(18,-25){\circle*{2}}
\put(28,-30){\circle*{2}}
\put(108,-10){\circle*{2}}
\put(117,-20){\circle*{2}}
\put(99,-20){\circle*{2}}
\put(108,-30){\circle*{2}}
\linethickness{0.2mm}
\multiput(28,-10)(0.12,-0.135){75}{\line(0,-1){0.15}}
\multiput(108,-10)(0.12,-0.135){75}{\line(0,-1){0.15}}
\multiput(28,-30)(0.12,0.135){75}{\line(0,-1){0.15}}
\multiput(108,-30)(0.12,0.135){75}{\line(0,-1){0.15}}
\multiput(19,-20)(0.12,0.135){75}{\line(0,-1){0.15}}
\multiput(99,-20)(0.12,0.135){75}{\line(0,-1){0.15}}
\multiput(99,-20)(0.12,-0.135){75}{\line(0,-1){0.15}}
\multiput(19,-20)(0.12,-0.135){75}{\line(0,-1){0.15}}
\multiput(28,-30)(0.12,0.0655){144}{\line(0,-1){0.15}}
\multiput(09,-20)(0.12,-0.065){162}{\line(0,-1){0.15}}
\multiput(28,-30)(0.12,0.05){200}{\line(0,-1){0.15}}
\put(28,-40){\circle*{2}}
\put(19,-50){\circle*{2}}
\put(28,-50){\circle*{2}}
\put(37,-50){\circle*{2}}
\put(19,-60){\circle*{2}}
\put(28,-60){\circle*{2}}
\put(37,-60){\circle*{2}}
\put(28,-70){\circle*{2}}
\put(19,-60){\line(0,1){10}}
\put(28,-70){\line(0,1){10}}
\put(28,-50){\line(0,1){10}}
\put(37,-60){\line(0,1){10}}
\multiput(28,-50)(0.12,-0.14){70}{\line(0,-1){0.15}}
\multiput(28,-40)(0.12,-0.14){70}{\line(0,-1){0.15}}
\multiput(28,-70)(0.12,0.14){70}{\line(0,-1){0.15}}
\multiput(28,-60)(0.12,0.14){70}{\line(0,-1){0.15}}
\multiput(19,-60)(0.12,-0.14){70}{\line(0,-1){0.15}}
\multiput(19,-50)(0.12,-0.14){70}{\line(0,-1){0.15}}
\multiput(19,-50)(0.12,0.14){70}{\line(0,-1){0.15}}
\multiput(19,-60)(0.12,0.14){70}{\line(0,-1){0.15}}
\linethickness{0.2mm}
\multiput(108,-40)(0.12,-0.135){75}{\line(0,-1){0.15}}
\multiput(108,-60)(0.12,0.135){75}{\line(0,-1){0.15}}
\multiput(99,-50)(0.12,0.135){75}{\line(0,-1){0.15}}
\multiput(99,-50)(0.12,-0.135){75}{\line(0,-1){0.15}}
\put(108,-70){\line(0,1){30}}
\put(108,-40){\circle*{2}}
\put(108,-60){\circle*{2}}
\put(99,-50){\circle*{2}}
\put(108,-50){\circle*{2}}
\put(117,-50){\circle*{2}}
\put(108,-70){\circle*{2}}
\put(18,-80){\circle*{2}}
\put(36,-80){\circle*{2}}
\put(27,-83){\circle*{2}}
\put(8,-95){\circle*{2}}
\put(15.5,-95){\circle*{2}}
\put(23,-95){\circle*{2}}
\put(30.5,-95){\circle*{2}}
\put(38,-95){\circle*{2}}
\put(45.5,-95){\circle*{2}}
\put(11.8,-103){\circle*{2}}
\put(19.5,-103){\circle*{2}}
\put(27.1,-103){\circle*{2}}
\put(34.6,-103){\circle*{2}}
\put(41.8,-103){\circle*{2}}
\linethickness{0.2mm}
\multiput(8,-95)(0.12,-0.27){32}{\line(0,-1){0.15}}
\multiput(15.5,-95)(0.12,-0.27){32}{\line(0,-1){0.15}}
\multiput(23,-95)(0.12,-0.27){32}{\line(0,-1){0.15}}
\multiput(30.5,-95)(0.12,-0.27){32}{\line(0,-1){0.15}}
\multiput(38,-95)(0.12,-0.27){32}{\line(0,-1){0.15}}
\multiput(11.8,-103)(0.12,0.27){32}{\line(0,-1){0.15}}
\multiput(19.5,-103)(0.12,0.27){32}{\line(0,-1){0.15}}
\multiput(27.1,-103)(0.12,0.27){32}{\line(0,-1){0.15}}
\multiput(34.6,-103)(0.12,0.27){32}{\line(0,-1){0.15}}
\multiput(41.8,-103)(0.12,0.27){32}{\line(0,-1){0.15}}
\multiput(18,-80)(0.12,-0.09){160}{\line(0,-1){0.15}}
\multiput(18,-80)(0.12,-0.14){100}{\line(0,-1){0.15}}
\multiput(18,-80)(0.12,-0.38){40}{\line(0,-1){0.15}}
\multiput(15.5,-95)(0.12,0.68){22}{\line(0,-1){0.15}}
\multiput(8,-95)(0.12,0.18){80}{\line(0,-1){0.15}}
\multiput(36,-80)(0.12,-0.18){80}{\line(0,-1){0.15}}
\multiput(36,-80)(0.12,-0.74){22}{\line(0,-1){0.15}}
\multiput(15.5,-95)(0.12,0.09){170}{\line(0,-1){0.15}}
\multiput(23,-95)(0.12,0.14){110}{\line(0,-1){0.15}}
\multiput(30.5,-95)(0.12,0.32){45}{\line(0,-1){0.15}}
\multiput(27,-83)(0.12,0.045){80}{\line(0,-1){0.15}}
\multiput(18,-80)(0.12,-0.045){80}{\line(0,-1){0.15}}
\put(108,-90){\circle*{2}}
\put(114,-95){\circle*{2}}
\put(102,-95){\circle*{2}}
\put(108,-100){\circle*{2}}
\put(108,-80){\circle*{2}}
\put(101,-80){\circle*{2}}
\put(92,-80){\circle*{2}}
\put(115,-80){\circle*{2}}
\put(124,-80){\circle*{2}}
\put(108,-90){\line(0,1){10}}
\multiput(108,-90)(0.12,0.18){60}{\line(0,-1){0.15}}
\multiput(108,-90)(0.12,0.08){130}{\line(0,-1){0.15}}
\multiput(108,-90)(0.12,-0.09){56}{\line(0,-1){0.15}}
\multiput(108,-100)(0.12,0.1){56}{\line(0,-1){0.15}}
\multiput(102,-95)(0.12,-0.09){56}{\line(0,-1){0.15}}
\multiput(102,-95)(0.12,0.1){56}{\line(0,-1){0.15}}
\multiput(92,-80)(0.12,-0.075){130}{\line(0,-1){0.15}}
\multiput(101,-80)(0.12,-0.17){60}{\line(0,-1){0.15}}
\end{picture}

\bigskip

\bigskip

\bigskip

\bigskip

\bigskip

\bigskip

\bigskip

\bigskip

\bigskip

\bigskip

\bigskip

\bigskip

\bigskip

\bigskip

\bigskip

\bigskip

\bigskip

\bigskip

\bigskip

\bigskip

\bigskip

\bigskip

\bigskip

\bigskip

\bigskip

\bigskip

\bigskip

\bigskip

\bigskip

\bigskip

\noindent\textsc{Example 2.}\textsf{\textbf{\ }}If{\normalsize \ }%
$(X,\succcurlyeq)$ is an antichain, $X^{\Uparrow}$ is a singleton, so
$\sigma(X,\succcurlyeq)$ is the one-element poset.

\bigskip

\noindent\textsc{Example 3.}\textsf{\textbf{\ }}Let{\normalsize \ }$A$ and $B$
be two nonempty disjoint sets, and $X:=A\cup B.$ Consider the (bipartite)
poset $(X,\succcurlyeq)$ where $a\succ b$ iff $a\in A$ and $b\in B.$ Then,
$\sigma(X,\succcurlyeq)$ is a two-element loset.

\bigskip

\noindent\textsc{Example 4.}\textsf{\textbf{\ }}The principal final segment
orders associated with interval orders are always linear. In fact, a partial
order $\succcurlyeq$ on a nonempty set $X$ is an interval order if and only if
$\sigma(X,\succcurlyeq)$ is a loset. Indeed, $(X,\succcurlyeq)$ does not
contain a copy of $\mathbf{2+2}{\normalsize \ }$iff either $x^{\Uparrow
}\subseteq y^{\Uparrow}$ or $y^{\Uparrow}\subseteq x^{\Uparrow}$ for every
$x,y\in X.$

\bigskip

\noindent\textsc{Example 5.}\textsf{\textbf{\ }}For any positive
integer{\normalsize \ }$n\geq2$, l{\normalsize et }$A:=\{a_{1},...,a_{n}\}$
and $B:=\{b_{1},...,b_{n}\}$ be disjoint sets. Let $X:=A\cup B,$ and consider
the partial order $\succcurlyeq$ on $X$ such that the only comparabilities are
of the form $b_{j}\succ a_{i}$ where $i$ and $j$ are distinct indices in
$\{1,...,n\}.$ The (bipartite) poset $(X,\succcurlyeq)$ defined this way is
called the \textbf{standard example }{\normalsize on }$2n$ points, and is
commonly denoted as $S_{n}.$ It was shown by Dushnik and Miller (1941) that
$\dim(S_{n})=n.$ It is easy to see that $\sigma(S_{n})$ is the poset that
obtains by attaching a bottom element to an $n$-element antichain. Thus, the
width of $\sigma(S_{n})$ matches that of $S_{n}$, but $\dim(\sigma(S_{n}))=2$.

\bigskip

\noindent\textsc{Example 6.}\textsf{\textbf{\ }}Consider the poset
$(\mathbb{N},|)$ where $|$ is the divisibility relation. In the case of this
poset, $x\,|\,y$ iff $x^{\Uparrow}\supseteq y^{\Uparrow}$ for every
$x,y\in\mathbb{N}$. Thus, $\sigma(\mathbb{N},|)$ is order-isomorphic to the
dual of $(\mathbb{N},|)$.

\subsection{Bounding dim$(X,\succcurlyeq)$ by the width of $\sigma
(X,\succcurlyeq)$}

We first show that 2 plus the width of the poset of all principal final
segments in a bipartite poset provides an upper bound for the dimension of the
mother poset.

\bigskip

\noindent\textsc{Lemma 3.}\textit{\ }\textsl{For any finite poset
}$(X,\succcurlyeq)$ \textsl{of height at most 2,}%
\[
\dim(X,\succcurlyeq)\leq\text{width}(\sigma(X,\succcurlyeq))+2.
\]

\textit{Proof. }{\normalsize If height}$(X,\succcurlyeq)=1,$ then
$(X,\succcurlyeq)$ is an antichain, so $\dim(X,\succcurlyeq)\leq2,$ and there
is nothing to prove. We thus assume {\normalsize height}$(X,\succcurlyeq)=2$.
Let $A$ be the set of all $\succcurlyeq$-minimal elements in $X,$ and $B$ that
of all $\succcurlyeq$-maximal elements in $X$. By assigning all $\succcurlyeq
$-isolated elements of $X$ (i.e., any element of $A\cap B$) to, say, A, we may
assume without loss of generality that $A$ and $B$ are disjoint. Put $k:=$
width$(\sigma(X,\succcurlyeq))$. By Dilworth's decomposition theorem,
$X^{\Uparrow}=\{a^{\Uparrow}:a\in A\}\cup\{\varnothing\}$ can be partitioned
into $k$ many $\supseteq$-chains in $X^{\Uparrow}$. In other words, there
exists a partition $\{A_{1},...,A_{k}\}$ such that $\{a^{\Uparrow}:a\in
A_{i}\}$ is a $\supseteq$-chain in $X^{\Uparrow}$ for each $i=1,...,k.$

Now fix any $i\in\{1,...,k\}.$ We claim that there exists a linear extension
$\trianglerighteq_{i}$ of $\succcurlyeq$ on $X$ such that $a\vartriangleright
_{i}b$ for all $(a,b)\in A_{i}\times B$ with $a\,\Vert\,b $. To see this,
enumerate $A_{i}$ as $\{a_{1},...,a_{m}\}$ so that $a_{1}^{\Uparrow}%
\subseteq\cdot\cdot\cdot\subseteq a_{m}^{\Uparrow}$. Let $B_{1}:=\{b\in
B:b\succ a_{1}\},$ $B_{j}:=\{b\in B:a_{j-1}\,\Vert\,b\succ a_{j}\},$
$j=2,...,m,$ and $B_{m+1}:=\{b\in B:a_{m}\,\Vert\,b\}.$ Note that%
\[
B_{1}\succ\{a_{1},...,a_{m}\},\,\,\,\,a_{1}\,\Vert\,B_{2}\succ\{a_{2}%
,...,a_{m}\},\text{ }...,\text{ }\{a_{1},...,a_{m-1}\}\,\Vert\,B_{m}\succ
a_{m}%
\]
and $\{a_{1},...,a_{m}\}\,\Vert\,B_{m+1}$. We may thus take $\trianglerighteq
_{i}$ to be a linear order on $X$ with%
\[
B_{1}\vartriangleright_{i}a_{1}\vartriangleright_{i}B_{2}\vartriangleright
_{i}a_{2}\vartriangleright_{i}\cdot\cdot\cdot\vartriangleright_{i}%
a_{m-1}\vartriangleright_{i}B_{m}\vartriangleright_{i}a_{m}\vartriangleright
_{i}B_{m+1}\vartriangleright_{i}A\backslash A_{i}%
\]
where $\trianglerighteq_{i}$ linearly orders the elements within each
$B_{1},...,B_{m+1}$ arbitrarily.

Finally, let $\trianglerighteq_{k+1}$ be any linear order on $X$ with
$B\vartriangleright_{k+1}A$, and define $\trianglerighteq_{k+2}$ to be the
linear order on $X$ with $B\trianglerighteq_{k+2}A$, and $x\trianglerighteq
_{k+2}y$ iff $y\trianglerighteq_{k+1}x$ whenever $\{x,y\}\subseteq A$ or
$\{x,y\}\subseteq B$. Then, $\succcurlyeq\,=\,\trianglerighteq_{1}\cap
\cdot\cdot\cdot\cap\trianglerighteq_{k+2}$. $\blacksquare$

\bigskip

The bound that we obtain in Lemma 3 for a finite bipartite poset
$(X,\succcurlyeq)$ is not meant to be sharp. (It is not!) Its desirable
feature is that it does not depend on the size of $X$. We will next extend
this bound to the case of all finite posets. For this, we need the following
spin off of the classical Szpilrajn theorem.

\bigskip

\noindent\textsc{Lemma 4.}\textit{\ }\textsl{Let }$(X,\succcurlyeq
)$\textsl{\ be a poset, and }$A$ \textsl{a nonempty subset of }$X$\textsl{.
Then, every linear extension of }$\succcurlyeq\!|_{A}$\textsl{\ can be
extended to a linear order on }$X$\textsl{\ that extends }$\succcurlyeq
$\textsl{.}

\smallskip

\textit{Proof. }Let $\trianglerighteq_{A}$ be a linear order on $A$ that
extends $\succcurlyeq\!|_{A}$. Define the binary relation $R$ on $X$ by
\[
x\,R\,y\,\,\,\text{iff\thinspace\thinspace\thinspace}x\succcurlyeq y\text{ or
}x\succcurlyeq a\trianglerighteq_{A}b\succcurlyeq y\text{ for some }a,b\in A.
\]
It is readily verified that $R$ is a partial order on $X.$ (Transitivity of
$R$ follows from the fact that $\succcurlyeq\!|_{A}$ is contained in
$\trianglerighteq_{A}$, and its antisymmetry follows from the antisymmetry of
$\succcurlyeq$ and $\trianglerighteq_{A}$.) Moreover, $R$ extends
$\succcurlyeq$. By Szpilrajn's theorem, therefore, there exists a linear
extension $\trianglerighteq$ of $R$ on $X.$ Clearly, $\trianglerighteq$
extends $\succcurlyeq$, and $\trianglerighteq\!|_{A}=$ $\trianglerighteq_{A}$.
$\blacksquare$

\bigskip

\noindent\textsc{Lemma 5.}\textit{\ }\textsl{For any finite poset
}$(X,\succcurlyeq)$\textsl{\ with }height$(X,\succcurlyeq)\geq2$,\textsl{\ }%
\[
\dim(X,\succcurlyeq)\leq\dbinom{\text{height}(X,\succcurlyeq)}{2}%
(\text{width}(\sigma(X,\succcurlyeq))+2).
\]

\textit{Proof. }Take any finite poset{\normalsize \ }$(X,\succcurlyeq)$, and
set{\normalsize \ }$k:=$ width$(\sigma(X,\succcurlyeq))$ and $h:=$
height$(X,\succcurlyeq).$ Also, for each $x\in X$, we denote the
$\succcurlyeq$-rank of $x$ by $r_{\succcurlyeq}(x),$ that is, $r_{\succcurlyeq
}(x):=\max\{\left\vert C\right\vert :C$ is a $\succcurlyeq$-chain in $X$ whose
$\succcurlyeq$-maximum element is $x\}.$ For each $i=1,...,h,$ we define
$X_{i}:=\{x\in X:r_{\succcurlyeq}(x)=i\}.$ Clearly, each $X_{i}$ is an
$\succcurlyeq$-antichain in $X{\normalsize ,}$ and $r_{\succcurlyeq
}(x)>r_{\succcurlyeq}(y)$ for all $x,y\in X$ with $x\succ y. $

Now fix any $i,j\in\{1,...,h\}$ with $i<j$. Let $\succcurlyeq_{ij}:=$
$\succcurlyeq\!|_{X_{i}\cup X_{j}}$, and note that the height of $(X_{i}\cup
X_{j},\succcurlyeq_{ij})$ is at most 2. On the other hand, since
\[
x^{\Uparrow,\succcurlyeq_{ij}}=x^{\Uparrow}\cap(X_{i}\cup X_{j})
\]
for any $x\in X_{i}\cup X_{j},$ we have width$((X_{i}\cup X_{j})^{\Uparrow
,\succcurlyeq_{ij}},\supseteq)\leq$ width$(X^{\Uparrow},\supseteq)=k.$ By
Lemma 3, therefore, $\dim(X_{i}\cup X_{j},\succcurlyeq_{ij})\leq k+2.$ We may
then choose a realizer $\mathcal{L}_{ij}^{\prime}$ for $\succcurlyeq_{ij}$
with $\left\vert \mathcal{L}_{ij}^{\prime}\right\vert \leq k+2$. By Lemma 4,
we may extend each member of $\mathcal{L}_{ij}^{\prime}$ to a linear order on
$X$ to obtain a set $\mathcal{L}_{ij}$ of linear extensions of $\succcurlyeq$
on $X$ with at most $k+2$ members. Finally, we set $\mathcal{L}:=\bigcup
\mathcal{L}_{ij}$ where the union is taken over all $i,j\in\{1,...,h\}$ with
$i<j$. Then, $\mathcal{L}$ is a collection of linear orders on $X$ with
$\left\vert \mathcal{L}\right\vert \leq\binom{h}{2}(k+2).$ Moreover,
$\mathcal{L}$ realizes $\succcurlyeq$ because if $x\,\Vert\,y$ for some
$x,y\in X$, we must have $x,y\in X_{i}\cup X_{j}$ for some $i,j\in\{1,...,h\}$
with $i<j$. (This is immediate if $r_{\succcurlyeq}(x)\neq r_{\succcurlyeq
}(y).$ If $r_{\succcurlyeq}(x)=r_{\succcurlyeq}(y)=i<h,$ we can choose any
$j\in\{1,...,h\}$ with $i<j$. Finally, if $r_{\succcurlyeq}(x)=r_{\succcurlyeq
}(y)=h$, then $x,y\in X_{h-1}\cup X_{h}$.) $\blacksquare$

\bigskip

We define the \textbf{incomparable height}{\normalsize \ }of a
poset{\normalsize \ }$(X,\succcurlyeq)$ by%
\[
\sup\{\left\vert C\right\vert :C\text{ is a}\succcurlyeq
\text{{\normalsize -chain in }}X\text{ such that }x\,\Vert\,C\text{ for some
}x\in X\},
\]
provided that $(X,\succcurlyeq)$ is not a chain. We denote this extended
natural number as height$_{\Vert}(X,\succcurlyeq),$ and set height$_{\Vert
}(X,\succcurlyeq):=0$ whenever $(X,\succcurlyeq)$ is a chain.

The following result introduces the final ingredient we need for the main
result of this paper.

\bigskip

\noindent\textsc{Lemma 6.}\textit{\ }\textsl{Let }$(X,\succcurlyeq
)$\textsl{\ be a finite poset that is not a chain. Then,}%
\[
\dim(X,\succcurlyeq)\leq\text{height}_{\Vert}(X,\succcurlyeq)(\max
\dim(A,\succcurlyeq\!|_{A}))
\]
\textsl{where the }$\max$\textsl{\ is taken over all subposets of
}$(X,\succcurlyeq)$\textsl{\ whose height is at most }height$_{\Vert
}(X,\succcurlyeq)$.

\smallskip

\textit{Proof. }Set $h:=$ height$(X,\succcurlyeq),$ and $d:=\max
\dim(A,\succcurlyeq\!|_{A})$ where $\max$ is taken over all subposets of
$(X,\succcurlyeq)$ whose height is at most\textsl{\ }height$_{\Vert
}(X,\succcurlyeq)$. Recall that the $\succcurlyeq$\textit{-rank} of an element
$x$ of $X$ is defined as $r(x):=\max\{\left\vert Y\right\vert :Y$ is a
$\succcurlyeq$-chain in $X$ such that $x$ is the $\succcurlyeq$-maximum
element of $Y\}$. We define $X_{i}:=\{x\in X:r(x)=i\}$ for each $i=1,...,h.$
Obviously, $\{X_{1},...,X_{h}\}$ is a partition of $X.$

Put $h_{\Vert}:=$ height$_{\Vert}(X,\succcurlyeq).$ We claim that $\left\vert
r(x)-r(y)\right\vert <h_{\Vert}$ for any $x,y\in X$ with $x\,\Vert\,y.$ To see
this, take any $\succcurlyeq$-incomparable $x,y\in X,$ and, say, $n:=r(x)\geq
r(y).$ Choose a $\succcurlyeq$-chain $\{x_{1},...,x_{n}\}$ in $X$ with
$x=x_{n}\succ\cdot\cdot\cdot\succ x_{1}$. It is plain that $y\,\Vert
\,\{x_{r(y)},...,x_{n}\}$ and $\left\vert \{r(y),...,n\}\right\vert
=n-r(y)+1.$ Thus, $r(x)-r(y)+1\leq h_{\Vert}.$

Consider partitioning $X$ into unions of at most $h_{\Vert}$ consecutive
$X_{i}$s. This gives $h_{\Vert}$ different partitions of $X.$ In view of the
claim we just proved, any two $\succcurlyeq$-incomparable points in $X$ belong
to a common cell in at least one of these partitions. By hypothesis, the
subposet of $(X,\succcurlyeq)$ whose ground set is one of the cells of any of
these partitions has dimension at most $d.$ For each partition, choose $d$
many linear extensions realizing every block, and concatenate the
corresponding extension in increasing block order to obtain $d$ many linear
extensions of $\succcurlyeq$. As any $x,y\in X$ with $x\,\Vert\,y$ belong to a
common cell in at least one of these $h_{\Vert}$ many partitions, the
extensions associated with that cell order $x$ and $y$ in both directions. It
follows that the collection of our $h_{\Vert}d$ many linear extensions
realizes $\succcurlyeq$. $\blacksquare$

\subsection{The Main Theorem}

The following is the main result of this paper.

\bigskip

\noindent\textsc{Theorem 7.}\textit{\ }\textsl{Every poset }$(X,\succcurlyeq
)$\textsl{\ with }height$_{\Vert}(X,\succcurlyeq)<\infty$ \textsl{and
}width$(\sigma(X,\succcurlyeq))<\infty$ \textsl{is finite-dimensional.}

\medskip

\noindent\textit{Proof. }Put $k:=$ width$(\sigma(X,\succcurlyeq))$ and $m:=$
height$_{\Vert}(X,\succcurlyeq)$. If $m=0,$ then $(X,\succcurlyeq)$ is a
chain, so there is nothing to prove. If $m=1,$ $x\,\Vert\,y\,\Vert\,z$ implies
either $x=z$ or $x\,\Vert\,z$. Thus, the binary relation $\approx$ on $X$ with
$x\approx$ $y$ iff $x=y$ or $x\,\Vert\,y$, is an equivalence relation. Notice
that either $A\succ B$ or $B\succ A$ for any distinct $A,B\in X/_{\approx}$.
Let $\trianglerighteq$ and $\trianglerighteq^{\prime}$ be linear orders on $X$
such that (i) $A\vartriangleright B$ iff $A\succ B$ iff $A\vartriangleright
^{\prime}B$, and (ii) $a\vartriangleright a^{\prime}$ iff $a^{\prime
}\vartriangleright^{\prime}a $ for all $a,a^{\prime}\in A$ and $A\in
X/_{\approx}$. Then, $\{\trianglerighteq,\trianglerighteq^{\prime}\}$ realizes
$\succcurlyeq$.

Next, assume $m\geq2,$ and consider any finite subposet $(Y,\succcurlyeq
\!|_{Y})$ of $(X,\succcurlyeq)$. If this poset is a chain, its dimension is 1,
so we assume otherwise. Take any nonempty subset $A$ of $Y$ such that
height$(A,\succcurlyeq\!|_{A})\leq$ height$_{\Vert}(Y,\succcurlyeq\!|_{Y}).$
Without loss of generality, we assume height$(A,\succcurlyeq\!|_{A})\geq2$
(otherwise, $\dim(A,\succcurlyeq\!|_{A})\leq2$). As containment relations
between final segments are preserved in any subposet, we have
width$(A^{\Uparrow,\succcurlyeq\!|_{A}},\supseteq)\leq k.$ Besides, it is
plain that height$_{\Vert}(Y,\succcurlyeq\!|_{Y})\leq m.$ By Lemma 5,
therefore, $\dim(A,\succcurlyeq\!|_{A})\leq\binom{m}{2}(k+2)$. In view of the
arbitrary choice of $A$ in $Y$, Lemma 6 then yields $\dim(Y,\succcurlyeq
\!|_{Y})\leq m\binom{m}{2}(k+2).$ Conclusion: the dimension of any finite
subposet of $(X,\succcurlyeq)$ is at most $m\binom{m}{2}(k+2)$. By Theorem 1,
therefore, $(X,\succcurlyeq)$ is finite-dimensional. $\blacksquare$

\bigskip

\noindent\textsc{Remark.} Neither of the two conditions of Theorem 7 is enough
to ensure finite-dimensionality. First, note that using the family of all
closed intervals with nonnegative integer endpoints yields an infinite
interval order. The dimension of this order is infinite, but the poset of its
principal final segments is merely a chain. Second, where $S_{n}$ is the
standard example on $2n$ points, taking the disjoint union of the posets
$S_{3},S_{4},S_{5},...$ yields a bipartite poset with $\dim(X,\succcurlyeq
)\geq\dim(S_{n})=n$ for every $n\geq3$. Thus, a poset with incomparable height
as low as 2 may still be infinite-dimensional.

\bigskip

\noindent\textsc{Corollary 8.}\textit{\ }\textsl{Let }$(X,\succcurlyeq
)$\textsl{\ be a countable poset with }height$_{\Vert}(X,\succcurlyeq)<\infty$
\textsl{and }width$(\sigma(X,\succcurlyeq))<\infty$. \textsl{Then, there exist
an }$n\in\mathbb{N}$ \textsl{and an injection }$f:X\rightarrow\mathbb{R}^{n}%
$\textsl{\ such that }$x\succcurlyeq y$ iff $f(x)\geq f(y)$\textsl{.}

\medskip

\noindent\textit{Proof. }By Theorem 7, there exist an $n\in\mathbb{N}$ and
linear orders $\trianglerighteq_{1},...,\trianglerighteq_{n}$ on $X$ with
$\succcurlyeq\,=\bigcap^{n}\trianglerighteq_{i}$. As $X$ is countable, for
each $i\in\{1,...,n\}$ there exists a real-valued injection $f_{i}$ on $X$
with $x\trianglerighteq_{i}y$ iff $f_{i}(x)\geq f_{i}(y)$. Set $f:=(f_{1}%
,...,f_{n})$. $\blacksquare$

\bigskip

The following corollary extends the applicability of Theorem 7.

\bigskip

\noindent\textsc{Corollary 9.}\textit{\ }\textsl{Let }$(X,\succcurlyeq
)$\textsl{\ be a poset. Suppose there exists a nonempty proper subset }$A$
\textsl{of }$X$\textsl{\ such that }

{\normalsize (}\textsl{a}{\normalsize )} width$(A,\succcurlyeq\!|_{A}%
)<\infty;$ \textsl{and}

{\normalsize (}\textsl{b}{\normalsize )} width$((X\backslash A)^{\Uparrow
},\supseteq)<\infty$ \textsl{and} height$_{\Vert}(X\backslash A,\succcurlyeq
\!|_{X\backslash A})<\infty$.

\noindent\textsl{Then,} $\dim(X,\succcurlyeq)<\infty$\textsl{.}

\medskip

\textit{Proof. }{\normalsize By Theorem 7, hypothesis (b) implies }%
$\dim(X\backslash A,\succcurlyeq\!|_{X\backslash A})<\infty$. Consequently, by
hypothesis (a) and Corollary 2,%
\[
\dim(X,\succcurlyeq)\leq\dim(X\backslash A,\succcurlyeq\!|_{X\backslash
A})+2\text{width}(A,\succcurlyeq\!|_{A})<\infty\text{. }\blacksquare
\]

\subsection{Finite-Dimensionality by Duality}

It is plain that for every poset $(X,\succcurlyeq),$ we have height$_{\Vert
}(X,\succcurlyeq)=$ height$_{\Vert}(X,\preccurlyeq)$ and $\dim(X,\succcurlyeq
)=\dim(X,\preccurlyeq).$ The following observation is thus an immediate
consequence of Theorem 7.

\bigskip

\noindent\textsc{Corollary 10.}\textit{\ }\textsl{Every poset }%
$(X,\succcurlyeq)$\textsl{\ with }height$_{\Vert}(X,\succcurlyeq)<\infty$
\textsl{and }width$(\sigma(X,\preccurlyeq))<\infty$ \textsl{is
finite-dimensional.}

\bigskip

Curiously, this result is able to identify finite-dimensional posets that
Theorem 7 cannot. The following example illustrates this possibility in the
context of bipartite posets.

\bigskip

\noindent\textsc{Example 7.}\textsf{\textbf{\ }}Let $a_{1},b_{1},c_{1}%
,a_{2},b_{2},c_{2},...$ be distinct objects, and set $A:=\{a_{1},a_{2},...\},$
$B:=\{b_{1},b_{2},...\}$ and $C:=\{c_{1},c_{2},...\}$. Put $X:=A\cup B\cup C,$
and let $\succcurlyeq$ be the partial order on $X$ such that $b_{m}\succ
a_{n}$ iff $m\geq n,$ and $c_{m}\succ a_{n}$ iff $m\leq n$ (with no other
strict comparisons). Then, $(X,\succcurlyeq)$ is a poset with
height$(X,\succcurlyeq)=2.$ As $a_{k}^{\Uparrow}$ and $a_{l}^{\Uparrow}$ are
not nested for any distinct $k,l\in\mathbb{N}$, width$(\sigma(X,\succcurlyeq
))=\infty,$ so Theorem 7 does not apply. On the other hand, $a_{m}%
^{\Uparrow,\preccurlyeq}=\varnothing,$ $b_{m}^{\Uparrow,\preccurlyeq}%
=\{a_{1},...,a_{m}\}$ and $c_{m}^{\Uparrow,\preccurlyeq}=\{a_{m}%
,a_{m+1},...\}$ for each $m\in\mathbb{N},$ whence width$(\sigma(X,\preccurlyeq
))=2.$ By Corollary 10, therefore, $(X,\succcurlyeq)$ is finite-dimensional.

\subsection{A Generalization}

The hypothesis that incomparable height of the subject poset be finite is
overly demanding in Theorem 7. This requirement can be relaxed if we can
decompose the poset into finitely many subposets each with finite incomparable height.

\bigskip

\noindent\textsc{Theorem 11.}\textit{\ }\textsl{Let }$(X,\succcurlyeq
)$\textsl{\ be a poset with }width$(\sigma(X,\succcurlyeq))<\infty.$
\textsl{If there exists a finite partition }$\{A_{1},...A_{n}\}$ \textsl{of
}$X$ \textsl{such that }height$_{\Vert}(A_{i},\succcurlyeq\,|_{A_{i}})<\infty$
\textsl{for each }$i=1,...,n$\textsl{, then }$(X,\succcurlyeq)$ \textsl{is
finite-dimensional.}

\bigskip

This is a nontrivial generalization of Theorem 7. For instance, if
$(X,\succcurlyeq)$ is the disjoint sum of two interval orders with finite
incomparable heights, it is quite possible that height$_{\Vert}(X,\succcurlyeq
)=\infty.$ (This is the case, for example, if one of these interval orders is
an infinite chain.) Then Theorem 7 does not apply, but Theorem 11 says that
$\dim(X,\succcurlyeq)<\infty$.

We will deduce Theorem 11 by means of an auxiliary result about dimension
estimation. First, we prove an extension theorem of Szpilrajn type.

\bigskip

\noindent\textsc{Lemma 12.}\textit{\ }\textsl{Let }$(X,\succcurlyeq
)$\textsl{\ be a poset, and suppose }$A$\textsl{ and }$B$\textsl{ are nonempty
disjoint subsets of }$X$\textsl{ such that }$x^{\Uparrow}$ \textsl{and
}$y^{\Uparrow}$ \textsl{are }$\supseteq$\textsl{-comparable for every }$x,y\in
A.$ \textsl{Then, there exists a linear extension }$\trianglerighteq$
\textsl{of }$\succcurlyeq$ \textsl{such that }$a\vartriangleright b$\textsl{
for all }$a\in A$ \textsl{and} $b\in B$\textsl{ with }$x\,\Vert\,y$.

\medskip

\textit{Proof. }Define the binary relation $R_{0}$ on $X$ by $a\,R_{0}\,b$ iff
$(a,b)\in A\times B$ and $a\,\Vert\,b,$ put $R:=$ $\succcurlyeq\cup\,R_{0}$,
and let $\trianglerighteq$ stand for the transitive closure of $R.$ It is
obvious that $\trianglerighteq$ is a preorder on $X.$ We claim that
$\trianglerighteq$ is antisymmetric. To see this, suppose $x\trianglerighteq
y\trianglerighteq x$ holds for some distinct $x,y\in X.$ Then, by definition
of transitive closure, there exist $k,l\in\mathbb{N}$ and $x_{0}%
,...,x_{k},y_{0},...,y_{l}\in X$ such that
\begin{equation}
x=x_{0}\,R\,\cdot\cdot\cdot\,R\,x_{k}=b=y_{0}\,R\cdot\cdot\cdot\,R\,y_{l}%
=x\label{tr}%
\end{equation}
At least one of the $R$s in this expression must be $R_{0},$ for otherwise our
claim readily follows from the fact that $\succcurlyeq$ is a partial order.
Moreover, we can use the transitivity of $\succcurlyeq$ to collapse any two
consecutive appearance of $\succcurlyeq$ in this expression to a single one.
Consequently, (\ref{tr}) implies that there exist finitely many pairs
$(a_{1},b_{1}),...,(a_{r},b_{r})\in A\times B$ such that
\begin{equation}
a_{1}\,\Vert\,b_{1}\succcurlyeq a_{2}\,\Vert\,b_{2}\succcurlyeq\cdot\cdot
\cdot\succcurlyeq a_{r}\,\Vert\,b_{r}\succcurlyeq a_{1}.\label{tr2}%
\end{equation}
Then, $b_{i}\in a_{i+1\,(\operatorname{mod}r)}^{\Uparrow},$ $i=1,...,r$
(because $A\cap B=\varnothing$). Since $b_{i}\,\Vert\,a_{i}$, and
$a_{i}^{\Uparrow}$ and $a_{i+1\,(\operatorname{mod}r)}^{\Uparrow}$ are
$\supseteq$-comparable, therefore, we find that $a_{i}^{\Uparrow}$ is a proper
subset of $a_{i+1\,(\operatorname{mod}r)}^{\Uparrow}$, for each $i=1,...,r$.
But then $a_{1}^{\Uparrow}\neq a_{1}^{\Uparrow},$ a contradiction.

We have thus proved that $\trianglerighteq$ is a partial order on $X$ that
extends $\succcurlyeq$ and satisfies $a\vartriangleright b$ for all $a\in A$
and $b\in B$ with $a\,\Vert\,b$. Applying the Szpilrajn theorem to
$\trianglerighteq$ completes the proof. $\blacksquare$

\bigskip

The following result is of independent interest, for it entails that a poset
whose principal initial segment poset has finite width is finite-dimensional
iff it admits a finite partition into finite-dimensional subposets.

\bigskip

\noindent\textsc{Proposition 13.}\textit{\ }\textsl{Let }$(X,\succcurlyeq
)$\textsl{\ be a poset with }width$(\sigma(X,\succcurlyeq))<\infty.$\textsl{
For any finite partition }$\{A_{1},...,A_{n}\}$\textsl{ of }$X$\textsl{,}%
\[
\dim(X,\succcurlyeq)\leq\sum_{i=1}^{n}\dim(A_{i},\succcurlyeq\,|_{A_{i}%
})+2(n-1)\text{width}(\sigma(X,\succcurlyeq)).
\]

\textit{Proof. }If $n=1$ there is nothing to prove, and it is enough to prove
the assertion for $n=2,$ as the general statement then follows by induction.
Let $\{A,B\}$ be a partition of $X,$ and put $k:=$ width$(\sigma
(X,\succcurlyeq)).$ By Dilworth's decomposition theorem, there are $k$ many
$\supseteq$-chains in $\sigma(X,\succcurlyeq),$ say, $\mathcal{C}%
_{1},...,\mathcal{C}_{k}$. We define%
\[
C_{i}:=\{x\in X:x^{\Uparrow}\in\mathcal{C}_{i}\},\text{ \thinspace\thinspace
}i=1,...,k.
\]
Fix any $i\in\{1,...,k\},$ and apply Lemma 12 to the sets $C_{i}\cap A$ and
$B$ to obtain a linear extension $\trianglerighteq_{i}$ of $\succcurlyeq$ such
that for any $(x,y)\in(C_{i}\cap A)\times B$ with $x\,\Vert\,y$ we have
$x\vartriangleright_{i}y.$ Then, apply Lemma 12 to the sets $C_{i}\cap B$ and
$A$ to obtain a linear extension $\trianglerighteq_{k+i}$ of $\succcurlyeq$
such that for any $(y,x)\in(C_{i}\cap A)\times B$ with $y\,\Vert\,x$ we have
$y\vartriangleright_{k+i}x.$ Finally, take any realization of  $\succcurlyeq
\,|_{A},$ linearly extend each member this realization to obtain a set
$\mathcal{A}$ of linear orders on $X$ such that $\{\trianglerighteq\,|_{A}:$
$\trianglerighteq\,\in\mathcal{A}\}$ realizes $\succcurlyeq\,|_{A}.$
Similarly, we find a set $\mathcal{B}$ of linear orders on $X$ such that
$\{\trianglerighteq\,|_{B}:$ $\trianglerighteq\,\in\mathcal{B}\}$ realizes
$\succcurlyeq\,|_{B}.$ Then, $\mathcal{A\cup B\cup\{}\trianglerighteq
_{1},...,\trianglerighteq_{2k}\}$ realizes $\succcurlyeq$. $\blacksquare$

\bigskip

Theorem 11 is now easily proved. Let $(X,\succcurlyeq)$\ be a poset with
width$(\sigma(X,\succcurlyeq))<\infty,$ and suppose $\{A_{1},...A_{n}\}$ is a
partition of\textsl{ }$X$ with\textsl{ }height$_{\Vert}(A_{i},\succcurlyeq
\,|_{A_{i}})<\infty,$ $i=1,...,n.$ As $x^{\Uparrow,\succcurlyeq\,|_{A_{i}}%
}=x^{\Uparrow}\cap A_{i}$ for each $x\in A_{i},$ we have width$(\sigma
(A_{i},\succcurlyeq\,|_{A_{i}}))\leq$ width$(\sigma(X,\succcurlyeq))<\infty,$
$i=1,...,n.$ Then, by Theorem 7, $\dim(A_{i},\succcurlyeq\,|_{A_{i}})<\infty$
for each $i=1,...,n.$ Applying Proposition 13 completes the proof.

\subsection{Applications}

In the remaining part of our work, we aim to illustrate the strength (as well
as the limitations) of Theorem 7 and Corollary 9 by means of some concrete applications.

\subsubsection{Interval Orders}

Let $(X,\succcurlyeq)$ be a poset with infinite width. Let $A$ be a proper
subset of $X$ such that (i) either $A=\varnothing$, or $(A,\succcurlyeq
\!|_{A})$ has finite width; and (ii) $(X\backslash A,\succcurlyeq
\!|_{X\backslash A})$ is an interval ordered set with finite incomparable
height. If $A=\varnothing$ and (ii) holds, then $\succcurlyeq$ is an interval
order on $X$, so $\sigma(X,\succcurlyeq)$ is a loset (Example 4), whence
width$(\sigma(X,\succcurlyeq))=1.$ By Theorem 7, thus: \textit{Every interval
order with finite incomparable height is finite-dimensional}. As the
incomparable height of any semiordered set is at most 2, a special case of
this result is: \textit{Every semiordered set is finite-dimensional}%
.\footnote{These results can also be obtained (and sharpened) by combining
known results of order-dimension theory with the compactness theorem. To wit,
Rabinovitch \cite{Rab1} proved that every finite semiordered set has dimension
at most 3. Combining this with Theorem 1 shows that every semiordered set has
dimension at most 3. On the other hand, Rabinovitch \cite{Rab2} proved that
the dimension of every finite interval ordered set $(X,\succcurlyeq)$ is at
most $1+$ height$(X,\succcurlyeq).$ A slight modification of Rabinovitch's
argument shows that we can take this bound as $1+$ height$_{\Vert
}(X,\succcurlyeq).$ Combining this with Theorem 1 then yields the fact that we
just proved about interval orders.} On the other hand, if $A\neq\varnothing$
and (ii) holds, then width$((X\backslash A)^{\Uparrow},\supseteq)=1,$ so
Corollary 9 entails that $(X,\succcurlyeq) $ is finite-dimensional.

To give a concrete illustration, let ${\normalsize \succcurlyeq}$ be the
partial order on $[-\infty,\infty]$ such that $x\succ y$ iff either $x=\infty$
and $y=-\infty,$ or $x,y\in\mathbb{R}$ and $x>y+1.$ Then, $([-\infty
,\infty],\succcurlyeq)$ is not an interval ordered set because restricting
this poset to $\{-\infty,0,2,\infty\}$ yields a subposet that is
order-isomorphic to $\mathbf{2}+\mathbf{2}$. But for $X:=[-\infty,\infty]$ and
$A:=\{-\infty,\infty\}$, $(X\backslash A,\succcurlyeq\!|_{X\backslash A})$ is
a semiordered set with incomparable height of $2.$ By the second part of what
we have found in the previous paragraph, therefore, $([-\infty,\infty
],\succcurlyeq)$ is finite-dimensional. (In fact, the dimension of this poset
is 3.)

\bigskip

\noindent\textsc{Remark.}\textsf{\textbf{\ }}The finite-dimensionality of
interval orders with finite incomparable height also follows from a theorem of
Kierstead and Trotter \cite{Kier-T}, together with the compactness of
order-dimension. Indeed, \cite{Kier-T} proved that, for every interval order
$\trianglerighteq$ on a finite set $N$, there is a positive integer
$d(N,\trianglerighteq)$ such that every finite interval order of dimension at
least $d(N,\trianglerighteq)$ contains a subposet order-isomorphic to
$(N,\trianglerighteq)$.

Now let $\succcurlyeq$ be any interval order on a set $X$ with $m:=h_{\Vert
}(X,\succcurlyeq)<\infty$. If $m=0,$ then $(X,\succcurlyeq)$ is a chain, so
there is nothing to prove. Otherwise, let $(N,\trianglerighteq)$ be the poset
where $N:=\{0,...,m+1\}$ and $m+1\vartriangleright\cdot\cdot\cdot
\vartriangleright1$ (with no other strict comparisons). Clearly, the
Kierstead-Trotter theorem applies to this poset. Moreover,
$(N,\trianglerighteq)$ cannot be order-isomorphic to any subposet of
$(X,\succcurlyeq)$ (because $h_{\Vert}(N,\trianglerighteq)=m+1$). It follows
that every finite subposet of $(X,\succcurlyeq)$ has dimension at most
$d(N,\trianglerighteq)$. By Theorem 1, therefore, $\dim(X,\succcurlyeq
)<\infty$.

\subsubsection{Finite-Dimensional Preordered Sets}

In decision-theoretic applications of order-dimension theory, one often takes
a preorder (= reflexive and transitive relation) as a primitive. (In that
context, one interprets a preorder as a preference relation of a decision
maker; see, for instance Ok \cite{Ok}). It is thus worth noting that Theorem 7
extends to the case of preorders by means of a straightforward factoring argument.

Let $(X,\succsim)$ be a preordered set; by $\succ$ and $\sim$ we denote the
asymmetric and symmetric parts of $\succsim$, respectively. We define the
partial order $\succcurlyeq$ on $X$ by $x\succcurlyeq y$ iff $x=y$ or $x\succ
y.$ (This is simply the smallest partial order on $X$ that contains the
asymmetric part of $\succsim$.)

\bigskip

\noindent\textsc{Proposition 14.}\textit{\ }\textsl{Let }$(X,\succsim
)$\textsl{\ be a preordered set such that }height$_{\Vert}(X,\succcurlyeq
)<\infty$ \textsl{and }width$(\sigma(X,\succcurlyeq))<\infty$. \textsl{Then,
there exist finitely many total preorders }$\succsim_{1},...,\succsim_{n}%
$\textsl{\ on }$X$ \textsl{such that }$\succsim\,=\bigcap^{n}\succsim_{i}$.

\medskip

\noindent\textit{Proof. }Obviously, $\sim$ is an equivalence relation on $X.$
For each $x\in X,$ we set $[x]:=\{y\in X:x\sim y\},$ and define $X/_{\sim
}:=\{[x]:x\in X\}$. Then, we define the partial order $\trianglerighteq$ on
$X/_{\sim}$ by $[x]\trianglerighteq\lbrack y]$ iff $x\succsim y.$ It is plain
that height$_{\Vert}(X/_{\sim},\trianglerighteq)\leq$ height$_{\Vert
}(X,\succcurlyeq)<\infty$. On the other hand, for every $x\in X,$ we have
$[x]^{\Uparrow,\trianglerighteq}=\{[y]:y\in x^{\Uparrow,\succcurlyeq}\}.$ It
follows that $\sigma(X/_{\sim},\trianglerighteq)$ and $\sigma(X,\succcurlyeq)$
are order-isomorphic, so they have the same widths. Thus, by Theorem 7, there
exist an $n\in\mathbb{N}$ and linear extensions $\trianglerighteq
_{1},...,\trianglerighteq_{n}$ of $\trianglerighteq$ on $X/_{\sim}$ such that
$\trianglerighteq\,=\bigcap^{n}\trianglerighteq_{i}$. But then $\succsim
\,=\bigcap^{n}\succsim_{i}$ where, for each $i,$ $\succsim_{i}$ is the total
preorder on $X$ with $x\succsim_{i}y$ iff $[x]\trianglerighteq_{i}[y].$
$\blacksquare$

\subsubsection{Containment Order for Balls in Hilbert Spaces}

Let $H$ be a real Hilbert space of dimension at least 2. We denote by $B[x;r]
$ the closed ball about $x\in H$ with radius $r>0,$ and note that%
\begin{equation}
B[x;r]\subseteq B[x^{\prime};r^{\prime}]\text{ \thinspace\thinspace iff
\thinspace\thinspace}\left\Vert x-x^{\prime}\right\Vert +r\leq r^{\prime
}\label{Hi}%
\end{equation}
for every $x,x^{\prime}\in H$ and $r,r^{\prime}>0$.

For any (fixed) integer $k\geq3$, let us choose $k$ many distinct unit vectors
$e_{1},...,e_{k}\in H,$ no two of which are antipodal. Let $\delta$ be a real
number such that%
\[
\max\left\{  1,\max_{i\neq j}\left\Vert e_{i}+e_{j}\right\Vert \right\}
<\delta<2.
\]
Next, choose $\varepsilon>0$ sufficiently small that $1+\varepsilon<\delta$
and
\[
t+s\left\langle e_{i},e_{j}\right\rangle >0\text{ \thinspace\thinspace for all
}i,j\in\{1,...,k\}\text{ and }s,t\in\lbrack1,1+\varepsilon].
\]
In this example, we consider closed balls centered at small dilations of
$e_{i}$s and $-e_{i}$s with sparse radii. More precisely, we put%
\[
\mathcal{B}_{m}:=\{B[(-1)^{m}te_{i};m\delta]:i=1,...,k\text{ and }1\leq
t\leq1+\varepsilon\}
\]
for each $m\in\mathbb{N},$ and consider the poset $(\mathcal{B},\supseteq)$
where $\mathcal{B}:=\bigcup_{m\geq1}\mathcal{B}_{m}$.

Let us first look into the incomparable height of this poset. It follows
easily from (\ref{Hi}) that each $\mathcal{B}_{m}$ is an $\supseteq
$-antichain. Moreover, the distance between the centers of any two elements of
$\mathcal{B}$ is at most $2(1+\varepsilon)$, so it is less than $2\delta$. It
thus follows from (\ref{Hi}) that any element of any $\mathcal{B}_{m}$ is
properly contained in every element of $\mathcal{B}_{n}$ whenever $n\geq m+2.$
In particular, any element of any $\mathcal{B}$ that is $\supseteq
$-incomparable to a member of $\mathcal{B}_{m}$ must belong to either
$\mathcal{B}_{m-1}$ or $\mathcal{B}_{m}$ or $\mathcal{B}_{m+1}$ (with
$\mathcal{B}_{0}:=\varnothing$). Conclusion: height$_{\Vert}(\mathcal{B}%
,\supseteq)\leq3$.

Next, we claim: width$(\sigma(\mathcal{B},\supseteq))\leq k$. To see this,
note first that if $n>m$, $S\in\mathcal{B}_{m}$ and $T\in\mathcal{B}_{n},$
then $S^{\Uparrow}\supseteq T^{\Uparrow}$. (Indeed, using (\ref{Hi}), one
readily sees that if $R\supset T$ holds for some $R\in\mathcal{B}_{l}$, then
$l\geq n+1\geq m+2.$) Now fix any $m\in\mathbb{N}$ and $i\in\{1,...,k\},$ and
put $S(t):=B[(-1)^{m}te_{i};m\delta]$ where $t$ varies over the interval
$[1,1+\varepsilon].$ Then, again by (\ref{Hi}), $S(t)\subset B[(-1)^{m+1}%
se_{j};(m+1)\delta]$ iff $\left\Vert te_{i}+se_{j}\right\Vert \leq\delta$ (for
any $s\in\lbrack1,1+\varepsilon]$). But $t\mapsto\left\Vert te_{i}%
+se_{j}\right\Vert ^{2}=t^{2}+2ts\left\langle e_{i},e_{j}\right\rangle +s^{2}$
is strictly increasing on $[1,1+\varepsilon]$ by our choice of $\varepsilon.$
It follows that $S(t)^{\Uparrow}\supseteq S(t^{\prime})^{\Uparrow}$ whenever
$t\leq t^{\prime}.$ Therefore, the principal final segments generated by
members of any fixed $\mathcal{B}_{m}$ form a union of at most $k$ $\supseteq
$-chains. Since the principal final segments generated by balls that belong to
different $\mathcal{B}_{m}$s are $\supseteq$-comparable, this proves our claim.

We may now apply our Theorem 7 to conclude: $\dim(\mathcal{B},\supseteq
)<\infty$.\footnote{There is a copy of $S_{k}$ in $(\mathcal{B},\supseteq),$
so $\dim(\mathcal{B},\supseteq)\geq k.$}

\subsubsection{Layered Incidence Orders}

Let $(X_{m})$ be a sequence of pairwise disjoint, nonempty sets, and define
$X:=X_{1}\cup X_{2}\cup\cdot\cdot\cdot$. For each $m\in\mathbb{N}%
{\normalsize ,}$ let $R_{m}$ be a nonempty subset of $X_{m+1}\times X_{m}$
(but we write $x\,R_{m}\,y$ instead of $(x,y)\in R_{m}$). We consider the
poset $(X,\succcurlyeq)$ where $x\succ y$ iff either $x\,R_{m}\,y$ for some
$m\in\mathbb{N}$, or $(x,y)\in X_{n}\times X_{m}$ for some $m,n\in\mathbb{N}$
with $n\geq m+2$ (with no other strict comparisons). In what follows, for any
$m\in\mathbb{N}$ and $v\in X_{m},$ we write $R_{m}[v]:=\{u\in X_{m+1}%
:u\,R_{m}\,v\},$ and put $\mathcal{R}_{m}:=\{R_{m}[v]:v\in X_{m}\}.$

Notice that every $\succcurlyeq$-chain in $X$ that is entirely $\succcurlyeq
$-incomparable with an element of $X$ is contained in three consecutive
$X_{m}$s, so height$_{\Vert}(X,\succcurlyeq)\leq3.$ Moreover, $x^{\Uparrow
}=R_{m}[x]\cup\bigcup_{i\geq m+2}X_{i}$ for every $x\in X_{m},$ $m\geq1,$ so
the principal final segments of elements of two distinct $X_{m} $s are always
comparable by ${\normalsize \supseteq}$. Besides, for any $x,y\in X_{m}$ (for
some $m\in\mathbb{N}$), we have $x^{\Uparrow}\subseteq y^{\Uparrow}$ iff
$R_{m}[x]\subseteq R_{m}[y].$ Therefore, if $\mathcal{A}$ is an
${\normalsize \supseteq}$-antichain in $X^{\Uparrow}$, all members of
$\mathcal{A}$ must be generated by elements that belong to a single (layer)
$X_{m}.$ Therefore, the cardinality of any such $\mathcal{A}$ is bounded above
by width$(\mathcal{R}_{m}{\normalsize ,\supseteq)}$ for some $m\in\mathbb{N}$.
Combining this observation with Theorem 7 yields: If $k:=\sup_{m\geq1}%
$width$(\mathcal{R}_{m}{\normalsize ,\supseteq)<\infty,}$ then
$(X,\succcurlyeq)$ is finite-dimensional.

This general construction captures many interesting examples of
finite-dimen-sional posets. In fact, the containment order for balls in
Hilbert spaces that we looked at above is a special case of this construction.
We give three more examples.

\textsf{\textbf{(a). }}Fix an arbitrary positive integer $k\geq3,$ and set
$X_{m}:=\{1,...,k\}\times\{m\}$ for each $m\in\mathbb{N}$. We define
$R_{m}\subseteq X_{m+1}\times X_{m}$ by $(i,m+1)\,R_{m}\,(j,m)$ iff $i\neq j$.
In this context $R_{m}[j,m]=X_{m+1}\backslash\{(j,m+1)\}.$ Then,
width$(\mathcal{R}_{m},\supseteq)=k$ for each $m\in\mathbb{N}$. By what we
have shown above, therefore, the induced poset $(X,\succcurlyeq)$ is finite-dimensional.

\textsf{\textbf{(b). }}Fix an arbitrary integer $k\geq3,$ and define
$X_{m}:=2^{\{1,...,k\}}\times\mathbb{R}\times\{m\}$ for each $m\in\mathbb{N}$.
We define $R_{m}\subseteq X_{m+1}\times X_{m}$ by $(A,s,m+1)\,R_{m}\,(B,t,m)$
iff $A\supseteq B$ and $s>t$. In this context $R_{m}%
[S,a,m]=\{(T,b,m+1):S\subseteq T$ and $b>a\}.$ For every fixed $S\subseteq
\{1,...,k\},$ these sets are nested as $a$ varies. As there are $2^{k}$
possible choices for $A,$ therefore, width$(\mathcal{R}_{m}%
{\normalsize ,\supseteq)\leq2}^{k}$ for every $m\in\mathbb{N}$. By what we
have shown above, then, the induced poset $(X,\succcurlyeq)$ is finite-dimensional.

\textsf{\textbf{(c). }}{\normalsize Let }$(M,d)$ be a metric space that
contains at least $k$ distinct points. Fix any distinct $c_{1},...,c_{k}\in M
$, and denote the closed $r$-ball about $c_{i}$ by $B[c_{i};r],$ $r>0.$ Let
$\mathcal{B}$ be the set of all such balls, and define%
\[
X_{m}:=\left\{
\begin{array}
[c]{ll}%
\mathcal{B}\,{\normalsize \times\{m\},} & \text{if }m\text{ is even}\\
M\times\{m\}, & \text{if }m\text{ is odd.}%
\end{array}
\right.
\]
Next, put $R_{m}:=X_{m+1}\times X_{m}$ if $m$ is odd, and set%
\[
(x,m+1)\,R_{m}\,(B[c_{i},r],m)\text{ iff \thinspace\thinspace\thinspace
}d(x,c_{i})\leq r
\]
if $m$ is even. In this context, $R_{m}[B[c_{i},r],m]=B[c_{i},r]\times\{m+1\}$
for each $i\in\{1,...,k\}$ and even $m,$ and $R_{m}[x,m]=\mathcal{B}%
\,{\normalsize \times\{m+1\}}$ for each $x\in M$ and odd $m.$ Therefore, if
$m$ is even, no $\supseteq$-antichain in $\mathcal{R}_{m}$ can have more than
$k$ members, and if $m$ is odd, $\mathcal{R}_{m}$ is a singleton. By what we
have shown above, then, the induced poset $(X,\succcurlyeq)$ is finite-dimensional.

\bigskip

\noindent\textsc{Remark.}\textsf{\textbf{\ }}None of the posets considered in
the previous example is interval ordered. In addition, they may well have
large dimension. For instance, in the context of the poset in part (a),
$(i,2)\succ(j,1)$ iff $i\neq j,$ for all $i,j=1,...,k$. It follows that
$(X,\succcurlyeq)$ contains a subposet order-isomorphic to the standard
example $S_{k},$ so $\dim(X,\succcurlyeq)\geq k.$

\subsubsection{Finite-Dimensional Abelian Po-Groups}

An \textbf{abelian po-group }(= \textbf{partially ordered group}) is a poset
$(X,\succcurlyeq)$ where $X=(X,+)$ is an abelina group, and $\succcurlyeq$ is
translation-invariant, that is, $x\succcurlyeq y$ implies $x+z\succcurlyeq
y+z$ for all $z\in X$. The \textbf{positive cone} of such a po-group is
defined as $X_{+}:=\{x\in X:x\succcurlyeq\mathbf{0}\}$, where $\mathbf{0}$ is
the identity of $X$; this set characterizes $\succcurlyeq$ as follows:
$x\succcurlyeq y$ iff $x-y\in X_{+}$. (Conversely, if $C$ is any subset of an
abelian group $X$ with $C+C\subseteq C$ and $C\cap-C=\{\mathbf{0\}}$, then
$(X,\succcurlyeq_{C})$ is a po-group, where $x\succcurlyeq_{C}y$ iff $x-y\in
C$.) We define $X_{++}:=X_{+}\backslash\{\mathbf{0}\}$; this is the
\textbf{strictly positive cone} of $(X,\succcurlyeq).$

We will now show that any abelian po-group $(X,\succcurlyeq)$ is
finite-dimensional provided that $X_{++}$ lies between two parallel halfspaces
determined by an additive functional, and that $X_{++}$ is upward closed under
the total preorder induced by that functional on a finite-index subgroup. More precisely:

\bigskip

\noindent\textsc{Proposition 15.}\textit{\ }\textsl{Let }$(X,\succcurlyeq
)$\textsl{\ be an abelian po-group. Suppose there exist a homomorphism
}$\varphi:X\rightarrow\mathbb{R}$\textsl{, a subgroup }$Y$\textsl{\ of }%
$X$\textsl{\ of finite index, and positive real numbers }$a$\textsl{\ and }%
$b$\textsl{\ with }$b\geq a$ \textsl{that satisfy the following properties}:

{\normalsize (}\textsl{a}{\normalsize )} $\varphi(x)\geq a$ \textsl{for every}
$x\in X_{++};$

{\normalsize (}\textsl{b}{\normalsize )} $x\in X_{++}$ \textsl{for every}
$x\in X$ \textsl{with} $\varphi(x)>b$; \textsl{and}

{\normalsize (\textsl{c})} $z+w\in X_{++}$ \textsl{for every} $w\in X_{++}$
\textsl{and} $z\in Y$ \textsl{with} $\varphi(z)\geq0$.

\noindent\textsl{Then,} $\dim(X,\succcurlyeq)<\infty$\textsl{.}

\medskip

\textit{Proof. }Take any $x,y\in X$ that belong to the same member of $X/Y,$
and suppose $\varphi(x)\geq\varphi(y).$ Then $z:=x-y\in Y$ and $\varphi
(z)\geq0.$ So, by hypothesis (c), $x^{\Uparrow}=x+X_{++}=y+(z+X_{++})\subseteq
y+X_{++}=y^{\Uparrow}$. Thus, the principal final segments generated by the
elements that come from the same coset of $Y$ form a $\supseteq$-chain. Since
$Y$ has finite index, therefore, width$(\sigma(X,\succcurlyeq))\leq\lbrack
X:Y]<\infty$.

Next, take any $y\in X$, and note that $x\,\Vert\,y$ implies that neither
$x-y$ nor $y-x$ belongs to $X_{+},$ so $\left\vert \varphi(x)-\varphi
(y)\right\vert \leq b$ by hypothesis (b). Now take any $r\in\mathbb{N}$ such
that there exist $x_{1},...,x_{r}$ in $X$ with $\{x_{1},...,x_{r}\}\,\Vert\,y$
and $x_{r}\succ\cdot\cdot\cdot\succ x_{1}$. Then, by hypothesis (a),
$\varphi(x_{i+1})-\varphi(x_{i})=\varphi(x_{i+1}-x_{i})\geq a$ for each
$i=1,...,r-1,$ whence
\[
(r-1)a\leq\varphi(x_{r})-\varphi(x_{1})=(\varphi(x_{r})-\varphi(y))+(\varphi
(y)-\varphi(x_{1}))\leq2b.
\]
We conclude that height$_{\Vert}(X,\succcurlyeq)\leq\lfloor\frac{2b}{a}%
\rfloor+1.$ By Theorem 7, then, $\dim(X,\succcurlyeq)<\infty$\textsl{.
}$\blacksquare$

\bigskip

\noindent\textsc{Example 8.}\textsf{\textbf{\ }}Consider the additive group
$\mathbb{Z}^{2},$ and the homomorphism $\varphi:\mathbb{Z}^{2}\rightarrow
\mathbb{R}$ with $\varphi(m,n):=m+\sqrt{2}n.$ We define%
\[
C:=\{(0,0)\}\cup\{(m,n)\in\mathbb{Z}^{2}:\varphi(m,n)>\tfrac{3}{2}\text{ if
}m\text{ is even, and }\varphi(m,n)>1\text{ if }m\text{ is odd}\}
\]
It is an easy exercise to check that $C+C\subseteq C$ and $C\cap-C=\{(0,0)\}.$
Consequently, $(\mathbb{Z}^{2},\succcurlyeq)$ is an abelian po-group where
$\succcurlyeq$ $:=$ $\succcurlyeq_{C}$. (Of course, $\mathbb{Z}_{+}^{2}=C$ in
this context.) Notice that $\{(m,n)\in\mathbb{Z}^{2}:0<\varphi(m,n)<\frac
{1}{2}\}$ is an infinite set (due to the irrationality of $\sqrt{2}$), so the
width of $(\mathbb{Z}^{2},\succcurlyeq)$ is infinite. But the conditions of
Proposition 15 are easily satisfied (with $Y:=2\mathbb{Z}\times\mathbb{Z}$,
$a=1$ and $b=\frac{3}{2}$), so $(\mathbb{Z}^{2},\succcurlyeq)$ is finite-dimensional.

\bigskip

\noindent\textsc{Remark.}\textsf{\textbf{\ }}In the example above,
$\varphi(m,n)>0$ implies $k(m,n)\in C$ for $k\in\mathbb{N}$ large enough. It
follows that every translation-invariant linear extension of $\succcurlyeq$ on
$\mathbb{Z}^{2}$ must declare $(m,n)$ positive. Since $\varphi$ is injective,
we conclude that there is a \textit{unique} translation-invariant linear
extension $\trianglerighteq$ of $\succcurlyeq$ on $\mathbb{Z}^{2}.$ (We have
$(m,n)\trianglerighteq(m^{\prime},n^{\prime})$ iff $\varphi(m,n)\geq
\varphi(m^{\prime},n^{\prime})$.) By contrast, the dimension of $(\mathbb{Z}%
^{2},\succcurlyeq)$ is strictly greater than 1 (as $\succcurlyeq$ is not
total). So, at least one linear extension that is part of any one realization
of $\succcurlyeq$ must fail being translation-invariant.

\bigskip

\noindent\textsc{Remark.}\textsf{\textbf{\ }}Let $(X,\succcurlyeq)$ be an
abelian po-group such that $X_{+}$ is unperforated (i.e., $nx\succcurlyeq
\mathbf{0}$ implies $x\succcurlyeq\mathbf{0}$ for all $n\in\mathbb{N}$ and
$x\in X$). In that case, width$(\sigma(X,\succcurlyeq))>1$ implies
width$(\sigma(X,\succcurlyeq))=\infty$, while, of course, $(X,\succcurlyeq)$
may still be finite-dimensional (as in $(\mathbb{Z}^{n},\geq)$). Consequently,
if width$(\sigma(X,\succcurlyeq))<\infty,$ we have width$(\sigma
(X,\succcurlyeq))=1,$ which means $\succcurlyeq$ is an interval order. But a
translation-invariant interval order on a group is a semiorder (cf.
\cite{P-Z}), so in this case, we find $\dim(X,\succcurlyeq)\leq3.$ All in all,
one cannot get much from the approach underlying Theorem 7 in the case of
po-groups with unperforated positive cones. By contrast, unperforation is a
necessary and sufficient condition for a translation-invariant partial order
on a torsion-free abelian group to have a realizer consisting of (possibly
infinitely many) translation invariant linear orders (cf Riella and Ok
\cite{O-R}).

\section{Open Problems}

While the present paper has identified some new classes of infinite posets
with finite dimension, it falls significantly short of discovering all such
posets. For instance, the canonical coordinatewise order of $\mathbb{R}^{2}$
violates both conditions of Theorem 7, and yet, its dimension is merely 2. We
were unable to find a set of sufficient conditions for finite-dimensionality
that encompass the examples we considered above in addition to the products of
finitely many chains. More generally, we do not know of a satisfactory
structural characterization of finite-dimensional posets in terms of intrinsic
order-theoretic properties. To wit, a classical theorem of analysis says that
a normed space is finite-dimensional iff its closed unit ball is compact (or
iff its algebraic and topological duals coincide). No comparably simple
structural characterization of finite-dimensional posets is known.

The question is interesting in the context of particular classes of posets as
well. For example, it is not known exactly when the lattice of subgroups of a
given abelian group is finite-dimensional. (As for simple examples, that
lattice is finite-dimensional in the case of any finite cyclic group or the
Pr\"{u}fer $p$-group, but it is infinite-dimensional in the case of, say,
$\mathbb{Z}$.) One can show that if the lattice of subgroups of a group $X$ is
finite-dimensional, then $X$ is a torsion group that contains only finitely
many elements with prime order. We do not know whether these necessary
conditions can be supplemented to yield a characterization of abelian groups
with finite-dimensional subgroup lattices.

\end{document}